\documentclass[11pt]{amsart}
\usepackage{amssymb,amsmath,mathtools,enumitem}
\usepackage[margin=1in]{geometry}
\usepackage{tikz}
\usepackage[colorlinks=true,linkcolor=blue,citecolor=blue,urlcolor=blue]{hyperref}

\newtheorem{theorem}{Theorem}[section]
\newtheorem{lemma}[theorem]{Lemma}
\newtheorem{proposition}[theorem]{Proposition}
\newtheorem{corollary}[theorem]{Corollary}
\newtheorem{thmx}{Theorem}

\newtheorem{corx}{Corollary}

\theoremstyle{definition}
\newtheorem{definition}[theorem]{Definition}
\newtheorem{remark}[theorem]{Remark}

\newcommand{\F}{\mathbb{F}}
\newcommand{\fl}{\mathfrak{l}}
\newcommand{\fp}{\mathfrak{p}}
\newcommand{\fn}{\mathfrak{n}}
\newcommand{\fP}{\mathfrak{P}}
\newcommand{\fL}{\mathfrak{L}}
\newcommand{\rhob}{\bar\rho_{\phi,\fl}}
\DeclareMathOperator{\Gal}{Gal}
\DeclareMathOperator{\sgn}{sgn}
\DeclareMathOperator{\Nm}{N}
\DeclareMathOperator{\End}{End}

\DeclareMathOperator{\ord}{ord}

\title{Uniformity Problem for Drinfeld modules with everywhere good reduction}
\author{Chien-Hua Chen}
\thanks{\textit{E-mail address}: \texttt{cc45@aub.edu.lb}}
\makeatletter
\g@addto@macro\@setauthors{%
  \par\vspace{0.5\baselineskip}
  {\centering\small
   Department of Mathematics, American University of Beirut\par}}
\makeatother

\begin{document}
\begin{abstract}
We study the residual Galois representations of Drinfeld $\F_q[T]$-modules over $\F_q(T)$ with
good reduction at every finite prime. Unlike elliptic curves over $\mathbb Q$, such Drinfeld modules exist
in every rank and form infinite families of unbounded height, so Serre's uniformity problem is
meaningful for them. In rank-two case with $q$ odd, we prove that the residual representation of every such module
without complex multiplication is surjective at every prime of degree at least $3$. For arbitrary rank $r$ coprime to the characteristic of $\F_q$, we determine exactly when the residual image normalizes a non-split Cartan subgroup at a prime $\fl$ whose residue field has more than $r+1$ elements. This situation occurs if and only if the Drinfeld module has complex multiplication by $\F_{q^r}[T]$ and the degree of $\fl$ is prime to $r$.  For odd prime rank $r$ smaller than the characteristic of $\F_q$, we reduce uniform surjectivity for non-CM Drinfeld modules to Aschbacher's class $\mathcal S$, at primes of degree larger than an explicit
bound depending only on $r$. In rank-three case we can exclude this class, and the residual
representation is surjective at every prime of degree at least $13$.\end{abstract}
\maketitle

\section{Introduction}

Let $A=\F_q[T]$, and $F=\F_q(T)$, where $q=p^f$ is a power of a prime $p$, and let $\phi$ be a Drinfeld $A$-module of rank $r\ge2$ over $F$. For a prime $\fl$ of $A$ we write $\F_\fl=A/\fl$, and $Q=q^{\deg\fl}$. For the mod-$\fl$ Galois representation we write
\[
\rhob\colon G_F\to\mathrm{Aut}(\phi[\fl])\simeq\mathrm{GL}_r(\F_\fl),\qquad G_\fl=\rhob(G_F).
\]
Pink and R\"utsche proved that the adelic image is open when $\End_{\bar F}(\phi)=A$ [PR09]. Hence $\rhob$ is surjective for all but finitely many $\fl$, with a bound depending on $\phi$. Explicit versions of this bound are known. For rank $2$, Chen and Lee [CL19] gave explicit
surjectivity results, and in arbitrary rank the author proved a Masser--W\"ustholz type bound
for the degree of the primes $\fl$ at which $\rhob$ is reducible [Che24]. These bounds depend on choice of Drinfeld module
$\phi$.

The \emph{uniformity problem} asks whether the bound can be chosen independently of the choice of $\phi$. Over $\mathbb Q$, the analogous question for elliptic curves (Serre's uniformity problem) remains open only in the non-split Cartan case; conjecturally, $\bar\rho_{E,\ell}$ is surjective for every non-CM $E/\mathbb Q$ and every prime $\ell>37$. This short paper treats the Drinfeld modules with good reduction at every finite prime. As there are no elliptic curves over $\mathbb Q$ with good reduction everywhere, this case of Drinfeld modules has no classical analogue. Over $F$, such Drinfeld modules are exactly those isomorphic to
\[
\phi_T=T+g_1\tau+\dots+g_{r-1}\tau^{r-1}+\Delta\tau^r,\qquad g_i\in A,\ \Delta\in\F_q^\times
\]
(Lemma~\ref{lem:goodmodel}). They form infinite families of unbounded height, so the problem is genuinely uniform.
The uniformity problem for rank-$2$ Drinfeld modules with good reduction at every finite prime was formulated by the
author in \cite[Conjecture 1, p.~62]{Che22} for $q\geq 5$. The following theorem establishes this conjecture for every
odd $q$, with a uniform bound independent of choice of $q$.

\begin{thmx}\label{thm:A}
Let $q$ be odd, and let $\phi$ have rank $2$ and good reduction at every finite prime. Then $\phi$ has complex multiplication if and only if $j(\phi)=0$. If $j(\phi)\ne0$, then $\rhob(G_F)=\mathrm{GL}_2(\F_\fl)$ for every prime $\fl$ with $\deg\fl\ge3$.
\end{thmx}

The bound needs no hypothesis on bad primes for the scalar twists of these modules.

\begin{corx}\label{cor:A}
Let $q$ be odd, and let $\phi$ have rank $2$ with $j(\phi)\in\F_q^\times A^{q+1}\setminus\{0\}$, with arbitrary bad reduction. Then $\rhob(G_F)\supseteq\mathrm{SL}_2(\F_\fl)$ for every prime $\fl$ with $\deg\fl\ge3$.
\end{corx}

Let $N\subset\mathrm{GL}_r(\F_\fl)$ be the normalizer of a non-split Cartan subgroup. For a Drinfeld module $\phi$ of prime rank $r$, at a prime $\fl$ of supersingular reduction, $G_\fl$ contains a Singer cycle, so by Kantor's theorem $G_\fl$ is either $\mathrm{GL}_r(\F_\fl)$ or contained in $N$ (Theorem~\ref{thm:kantor}). At these primes the non-split Cartan case is therefore the essential one.

\begin{thmx}\label{thm:B}
Let $p\nmid r$, and let $\phi$ have rank $r$ and good reduction at every finite prime. If $G_\fl\subseteq N$ for some $\fl$ with $Q-1>r$, then $\phi\simeq T+\Delta\tau^r$ for some $\Delta\in\F_q^\times$, a module with complex multiplication by $\F_{q^r}[T]$, and $\gcd(\deg\fl,r)=1$. Conversely, $T+\Delta\tau^r$ has $G_\fl\subseteq N$ for every $\fl$ with $\gcd(\deg\fl,r)=1$.
\end{thmx}

\begin{thmx}\label{thm:C}
Let $r$ be an odd prime with $p>r$, let $\phi$ have rank $r$ and good reduction at every finite prime, and assume $\phi\not\simeq T+\Delta\tau^r$ for all $\Delta\in\F_q^\times$. Put $B_r=\max_{1\le d\le r/2}\binom rd^2(1+d/r)$.
\begin{enumerate}[label=(\alph*)]
\item If $\phi$ has supersingular reduction at $\fl$ and $Q-1>r$, then $\rhob(G_F)=\mathrm{GL}_r(\F_\fl)$.
\item If $\deg\fl>B_r$, then $\rhob$ is irreducible, and either $\rhob(G_F)=\mathrm{GL}_r(\F_\fl)$, or $\phi$ has non-supersingular reduction at $\fl$ and $G_\fl$ lies in a member of Aschbacher's class $\mathcal S$.
\item If $r=3$, then $\rhob(G_F)=\mathrm{GL}_3(\F_\fl)$ for every $\fl$ with $\deg\fl\ge13$.
\end{enumerate}
\end{thmx}

By Remark~\ref{rem:cm}, the Drinfeld modules excluded in Theorem~\ref{thm:C} are exactly those with complex
multiplication. Part (a) concerns only supersingular primes, while (b) and (c) hold at every prime of large degree. At a prime of reduction height $h<r$, there is no Singer cycle, so every Aschbacher class must be treated. The members of $\mathcal S$ normalize an absolutely irreducible quasisimple subgroup that does not come from the geometric classes. When $r=3$, there are two such groups up to isomorphism, and inertia at $\fl$ excludes both. Irreducibility holds in every rank (Proposition~\ref{prop:irr}). For the CM modules $T+\Delta\tau^r$, the image lies in $N$ when $\gcd(\deg\fl,r)=1$, and preserves a decomposition into $r$ lines when $r\mid\deg\fl$ (Proposition~\ref{prop:mono}).

The proofs consist of four ingredients. First, the tame inertia at $\fl$ forces the reduction type of $\fl$ to be supersingular and the image to be the full normalizer (Theorem~\ref{thm:full}). Second, class field theory for $F$, which has class number one and a rational place at $\infty$, identifies the quotient character $G_F\to N/C$ with the constant-field character (Proposition~\ref{prop:cft}). This replaces Minkowski's theorem, the key step for semistable elliptic curves over $\mathbb Q$ [Ser72, \S5]. Third, a non-split Cartan image forces $\rhob$ to be isomorphic to the representation attached to the CM module $T+\Delta\tau^r$ (Proposition~\ref{prop:congruence}). Finally, the decomposition group at $\infty$ acts on the period lattice through a finite group with characteristic polynomials independent of $\fl$, which we compute from the $\infty$-adic Newton polygon (Propositions~\ref{prop:split}, \ref{prop:general}); this distinguishes $\phi$ from $T+\Delta\tau^r$. The use of the decomposition group at $\infty$ and of constant-field extensions goes back to P\'al [P\'al10], which was used to exclude rational isogenies for rank $r=2$, and $q=2$ case. Theorem~\ref{thm:A} also uses the classification of rational isogenies of rank-$2$ Drinfeld modules by Ishii and Sakamoto [IS26], which extends results of P\'al [P\'al10] and Armana, Ho and Papikian [AHP25].

Theorem~\ref{thm:C} needs three further ingredients. Reducible images are excluded by comparing the Frobenius eigenvalues at two primes of degree one, whose ratio is controlled by class field theory (Proposition~\ref{prop:irr}). Imprimitive images are excluded by a split analogue of Proposition~\ref{prop:congruence}, in which the Hurwitz genus formula replaces Proposition~\ref{prop:cft} (Proposition~\ref{prop:mono}). Finally, the eigenvalues of inertia at a non-supersingular prime exclude the subfield, extraspecial and classical classes (Lemma~\ref{lem:ordinary}).

\section*{Acknowledgement}
The author is partially supported by the CAMS Fellowship for the 2026--2027 cycle.

\section*{AI disclosure}
Anthropic's Claude was used to proofread the manuscript and to improve its exposition. The author
takes full responsibility for the mathematical content and the final text.
\section{Preliminaries}

\subsection{Notation and conventions}
Throughout, $q=p^f$ is a power of the prime $p$, $A=\F_q[T]$ and $F=\F_q(T)$. Every nonzero prime ideal $\fp=(\alpha_\fp)$ of $A$ is generated by a unique monic irreducible polynomial $\alpha_\fp$, and $\deg\fp:=\deg \alpha_\fp$. We write $F_\fp$ for the completion of $F$ at $\fp$, $v_\fp$ for its normalized valuation, and $F_\infty=\F_q((1/T))$ for the completion at the place $\infty$, with $v_\infty(T)=-1$.

For a prime $\fl$ we put
\[
\F_\fl=A/\fl,\qquad Q=\#\F_\fl=q^{\deg\fl}.
\]
\emph{Drinfeld modules.} Let $L$ be a field with an $\F_q$-algebra map $\iota\colon A\to L$, and let $L\{\tau\}$ be the twisted polynomial ring with $\tau c=c^q\tau$ for $c\in L$. A Drinfeld $A$-module of rank $r$ over $L$ is an $\F_q$-algebra homomorphism $\psi\colon A\to L\{\tau\}$, $a\mapsto\psi_a$, determined by
\[
\psi_T=\iota(T)+g_1\tau+\dots+g_r\tau^r,\qquad g_i\in L,\ g_r\ne0 .
\]
Here $\iota$ is the inclusion when $L\supseteq F$, and $\iota$ is the reduction map when $L$ is an extension of $A/\fp$. A morphism $\psi\to\psi'$ over $L$ is an $f\in L\{\tau\}$ with $f\psi_a=\psi'_af$ for all $a\in A$. An isomorphism is a morphism given by a constant $u\in L^\times$, so that $\psi'_T=u\psi_Tu^{-1}$. For $\phi$ over $F$, the ring $\End_{\bar F}(\phi)$ is commutative and is a projective $A$-module
whose rank divides $r$ (see [Pap23, Ch.~3]). We say that $\phi$ has \emph{complex multiplication}
(CM) if $\End_{\bar F}(\phi)\ne A$. When $r$ is prime, this means that $\End_{\bar F}(\phi)$ is
an order in a field of degree $r$ over $F$.

For a Drinfeld module $\phi$ over $F$, we set $\phi[\fl]=\{x\in F^{\rm sep}:\phi_{\alpha_\fl}(x)=0\}$. This is a $\F_\fl$-vector space of dimension $r$ with a continuous action of $G_F=\Gal(F^{\rm sep}/F)$, which defines
\[
\rhob\colon G_F\to\mathrm{GL}_{\F_\fl}(\phi[\fl])\simeq\mathrm{GL}_r(\F_\fl),\qquad G_\fl:=\rhob(G_F).
\]
For a prime $\fp$ unramified in $\rhob$, $\mathrm{Frob}_\fp$ denotes an arithmetic Frobenius at $\fp$, acting on the residue field by $x\mapsto x^{q^{\deg\fp}}$.\\
\emph{Good reduction.} Let $K$ be a field complete with respect to a discrete valuation $v$, with ring of integers $O_K$, and with an $\F_q$-algebra map $A\to O_K$. A Drinfeld module $\psi$ of rank $r$ over $K$ has \emph{good reduction} if there is $u\in K^\times$ such that $u\psi_Tu^{-1}$ has all coefficients in $O_K$ and leading coefficient in $O_K^\times$. Then the reduction of $u\psi u^{-1}$ modulo the maximal ideal is a Drinfeld module of rank $r$ over the residue field. We say that $\phi$ over $F$ has good reduction at $\fp$ if it has good reduction over $F_\fp$.
\begin{definition}\label{def:height}
Let $\psi$ be a Drinfeld module of rank $r$ over $k=A/\fp$, where $\iota\colon A\to k$ is the
reduction map. By [Gek91, \S4], the lowest nonzero term of $\psi_{\alpha_\fp}$ has $\tau$-degree
$h\deg\fp$ for an integer $1\le h\le r$, called the \emph{height} of $\psi$. We say $\psi$ is
\emph{ordinary} if $h=1$, and \emph{supersingular} if $h=r$.

Let $\phi$ over $F$ have good reduction at $\fp$. The \emph{height of $\phi$ at $\fp$} is the
height of the reduction of $u\phi u^{-1}$, with $u\in F_\fp^\times$ as above. We say that $\phi$ has
\emph{ordinary} (resp. \emph{supersingular}) \emph{reduction} at $\fp$ if this reduction is
ordinary (resp. supersingular). 
\end{definition}
Note that the height does not depend on the choice of $u$. Two admissible choices
differ by a unit of $O_{F_\fp}$, so the two reductions are conjugate by a nonzero constant, and
such a conjugation preserves $\tau$-degrees.

\emph{Non-split Cartan subgroups.} Let $E=\F_{Q^r}$ be the extension of $\F_\fl$ of degree $r$, and let ${\rm Fr}_E\in\Gal(E/\F_\fl)$ be the Frobenius automorphism $x\mapsto x^Q$, which generates $\Gal(E/\F_\fl)$. Regard $E$ as an $r$-dimensional $\F_\fl$-vector space, and put
\[
C=\{x\mapsto ax:a\in E^\times\}\simeq E^\times,\qquad N=\{x\mapsto a{\rm Fr}_E^i(x):a\in E^\times,\ 0\le i<r\}=C\rtimes\langle {\rm Fr}_E\rangle,
\]
subgroups of $\mathrm{GL}_{\F_\fl}(E)$. By Lemma~\ref{lem:normalizer}, $N$ is the normalizer of $C$, and $N/C\simeq \mathbb{Z}/(r)\simeq\Gal(E/\F_\fl)$. A \emph{non-split Cartan subgroup} of $\mathrm{GL}_{\F_\fl}(\phi[\fl])$ is the image of $C$ under some $\F_\fl$-linear isomorphism $E\simeq\phi[\fl]$; all of them are conjugate. We write $G_\fl\subseteq N$ if, for some such isomorphism, $G_\fl$ is contained in the image of $N$, that is, if $G_\fl$ normalizes a non-split Cartan subgroup. In that case we identify $G_\fl$ with a subgroup of $N$ and write
\[
\chi_\fl\colon G_F\xrightarrow{\ \rhob\ }N\to N/C\simeq\mathbb Z/(r),
\]
where ${\rm Fr}_E$ corresponds to $1$.

\subsection{Results from the literature}
We will use the following results.

\begin{theorem}[Gekeler {[Gek91]}; Hsia--Yu {[HY00]}]\label{thm:frob}
Let $\psi$ be a Drinfeld module of rank $s$ over $k=A/\fp$, and let $\pi=\tau^{\deg\fp}\in\End_k(\psi)$. The characteristic polynomial
\[
P(X)=X^s+a_1X^{s-1}+\dots+a_s
\]
of $\pi$ on the Tate module $T_\fl\psi$, $\fl\ne\fp$, lies in $A[X]$ and is independent of $\fl$. Moreover $P(\pi)=0$ in $\End_k(\psi)$, $a_s=\epsilon \alpha_\fp$ for some $\epsilon\in\F_q^\times$, and $\deg a_i\le i\deg\fp/s$ for $1\le i\le s$. See also [Pap23, Ch.~4].
\end{theorem}

\begin{theorem}[Drinfeld {[Dri74, \S3]}; see {[Pap23, Ch.~5]}]\label{thm:anal}
Over $\mathbb C_\infty$, $\phi$ corresponds to a discrete $A$-lattice $\Lambda_\infty\subset\mathbb C_\infty$ of rank $r$, with exponential function $e_{\Lambda_\infty}$ satisfying $e_{\Lambda_\infty}(az)=\phi_a(e_{\Lambda_\infty}(z))$ for all $a\in A$.
\end{theorem}

\begin{theorem}[Dickson; see {[Hup67, Hauptsatz II.8.27]}]\label{thm:dickson}
Let $Q$ be an odd prime power. Every subgroup of $\mathrm{PGL}_2(\F_Q)$ is cyclic, dihedral, isomorphic to $A_4$, $S_4$ or $A_5$, contained in the image of a Borel subgroup, or lies between $\mathrm{PSL}_2(\F_{Q'})$ and $\mathrm{PGL}_2(\F_{Q'})$ for a subfield $\F_{Q'}\subseteq\F_Q$.
\end{theorem}

\begin{theorem}[Ishii--Sakamoto {[IS26, Thm.~1.1]}]\label{thm:isog}
Let $\fn\subset A$ be an ideal with $\deg\fn\ge3$. Then the Drinfeld modular curve $Y_0(\fn)$ has no $F$-rational points, except for one CM point when $q=3$ and $\fn=(T^3-T\pm1)$.
\end{theorem}

\noindent For earlier results, see P\'al [P\'al10] for $q=2$ and Armana, Ho and Papikian [AHP25].

\begin{theorem}[van der Heiden {[vdH04]}]\label{thm:det}
Let $\phi_T=T+\dots+\Delta\tau^r$ be a Drinfeld module of rank $r$ over a field $L$. Then $\det\rhob$ is the mod-$\fl$ representation of the rank-one Drinfeld module $T+(-1)^{r-1}\Delta\tau$.
\end{theorem}

\begin{theorem}[Kantor {[Kan80]}; see also {[Ber00]}]\label{thm:singer}
If a subgroup of $\mathrm{GL}_n(\F_Q)$ contains an element of order $Q^n-1$, then it has a normal subgroup $\mathrm{GL}_{n/s}(\F_{Q^s})$, naturally embedded, for some $s\mid n$.
\end{theorem}

\noindent Bereczky [Ber00] determines the maximal overgroups of Singer elements in the finite classical groups, giving an independent proof of Theorem~\ref{thm:singer} that uses the classification of finite simple groups.

We also use class field theory for global and local function fields [Neu99, Chs.~V, VI], in particular that the image of $U^1_K$ under the local reciprocity map is the wild inertia group of the maximal abelian extension [Ser79, Ch.~XV, \S2]. For tame inertia [Ser79, Ch.~IV, \S2]: its image in a finite quotient is cyclic, generated by the image of some $t$, and a Frobenius lift $\sigma$ satisfies $\sigma t\sigma^{-1}=t^{\#k}$, where $k$ is the residue field.

\subsection{Linear algebra of $N$}
The following facts are standard, we include short proofs of the statements in the form we use.

\begin{lemma}\label{lem:lines}
Let $\eta_0\colon E\hookrightarrow\bar \F_\fl$ be a $\F_\fl$-embedding and $\eta_k=\eta_0\circ {\rm Fr}_E^k$ for $k\in\mathbb Z/(r)$. Then $x\otimes1\mapsto(\eta_k(x))_k$ is an isomorphism $E\otimes_{\F_\fl}\bar \F_\fl\to\bar \F_\fl^{\,r}$, under which $g(x)=ax^{Q^i}$ becomes $(y_k)_k\mapsto(\eta_k(a)y_{k+i})_k$.
\end{lemma}
\begin{proof}
$E/\F_\fl$ is separable with the $r$ distinct embeddings $\eta_k$, and $\eta_k(ax^{Q^i})=\eta_k(a)\eta_{k+i}(x)$.
\end{proof}

\begin{lemma}\label{lem:normalizer}
The normalizer of $C$ in $\mathrm{GL}_{\F_\fl}(E)$ is $N$.
\end{lemma}
\begin{proof}
Clearly $N$ normalizes $C$. Conversely, let $x$ normalize $C$. The $\F_\fl$-subalgebra of $\End_{\F_\fl}(E)$ spanned by $C$ is the field $E$ acting by multiplication, and conjugation by $x$ restricts to a $\F_\fl$-algebra automorphism of it, say ${\rm Fr}_E^i$. Then ${\rm Fr}_E^{-i}\circ x$ commutes with every multiplication map, so it is $E$-linear on the one-dimensional $E$-vector space $E$, i.e.\ multiplication by some $a\in E^\times$. Hence $x={\rm Fr}_E^i\circ a={\rm Fr}_E^i(a){\rm Fr}_E^i\in N$.
\end{proof}

\begin{lemma}\label{lem:eig}
Let $g(x)=ax^{Q^i}$, let $e=r/\gcd(i,r)$ be its order in $N/C$, let $E'=\F_{Q^{r/e}}$, and $b=\Nm_{E/E'}(a)$. Then $g^e$ is multiplication by $b$, and $\det(X-g)=\prod_{\eta'}(X^e-\eta'(b))$ over the $r/e$ embeddings $\eta'\colon E'\hookrightarrow\bar \F_\fl$.
\end{lemma}
\begin{proof}
$g^e(x)=a\,a^{Q^i}\cdots a^{Q^{(e-1)i}}x=bx$. By Lemma~\ref{lem:lines}, $g$ is a weighted permutation matrix for $k\mapsto k+i$, with $r/e$ cycles of length $e$. A weighted $e$-cycle with weight product $\beta$ has characteristic polynomial $X^e-\beta$, and the weight product on the cycle through $k$ is $\eta_k(b)$.
\end{proof}

\begin{corollary}\label{cor:eig}
\begin{enumerate}[label=(\alph*)]
\item\label{cor:fixed} If $g\in N$ has an eigenvalue $\lambda$ with $\lambda^m=1$, then $g^{rm}=1$. If moreover $g\in C$, then $g^m=1$.
\item\label{cor:rat} If $g\in C$ has an eigenvalue in $\F_\fl$, then $g$ is scalar. If $g\in N$ has order $e$ in $N/C$ and all eigenvalues in $\F_q^\times$, its eigenvalue multiset is the union of the root multisets of $r/e$ polynomials $X^e-\beta_k$, $\beta_k\in\F_q^\times$; if $p\nmid e$, then $e\mid q-1$ and each root multiset is a coset of $\mu_e$.
\end{enumerate}
\end{corollary}
\begin{proof}
(a) $g^r=c\cdot$ with an eigenvalue $\lambda^r$, so $c^m\cdot$ has eigenvalue $1$, i.e.\ $\eta_k(c^m)=1$ for some $k$, so $c^m=1$. The case $g\in C$ is the same with $g$ in place of $g^r$. (b) If $g=a\cdot$ and $\eta_k(a)\in \F_\fl$, then $a\in \F_\fl$ since $\eta_k$ is injective and fixes $\F_\fl$. The rest is Lemma~\ref{lem:eig} with $\beta_k=\lambda^e$.
\end{proof}

\begin{lemma}\label{lem:lattice}
Let $\Lambda$ be a free $A$-module of rank $t$ and $\gamma\in\mathrm{GL}(\Lambda)$ of finite order. Then $\det(X-\gamma)\in\F_q[X]$, and it is the characteristic polynomial of $\gamma$ on $\Lambda/\fl\Lambda$ for every $\fl$.
\end{lemma}
\begin{proof}
If $\ord\gamma=p^am$ with $p\nmid m$, every eigenvalue $\mu$ satisfies $(\mu^m)^{p^a}=1$, hence $\mu^m=1$. So the coefficients lie in $A\cap\bar\F_q=\F_q$, and reduction modulo $\fl$ fixes them.
\end{proof}

\begin{lemma}[CM modules]\label{lem:cm}
Suppose $\End_{\bar F}(\phi)$ is an order $O$ in a field $K$ of degree $r$ over $F$, and $\fl$ is inert in $K$ and prime to the conductor of $O$. Then $G_\fl\subseteq N$.
\end{lemma}
\begin{proof}
The image of $O$ in $\End(\phi[\fl])$ is $O/\fl O\simeq\F_{Q^r}$, a field; it is nonzero and unital, hence injective. For $\sigma\in G_F$ and $f\in O$, $\sigma(f)\in O$ and $\rhob(\sigma)\bar f\rhob(\sigma)^{-1}=\overline{\sigma(f)}$, so $G_\fl$ normalizes $\F_{Q^r}^\times$, which is a non-split Cartan subgroup of $\mathrm{GL}_{\F_\fl}(\phi[\fl])$: choosing $0\ne x_0\in\phi[\fl]$, the map $O/\fl O\to\phi[\fl]$, $\bar f\mapsto\bar f(x_0)$, is a $\F_\fl$-linear isomorphism carrying multiplication to the action of $O/\fl O$. Apply Lemma~\ref{lem:normalizer}.\end{proof}

\section{Local inertia and the global character}\label{sec:levelchar}

In \S\S\ref{sec:levelchar}--\ref{sec:good} the module $\phi$ has good reduction at $\fl$, with an integral model with unit leading coefficient. Let $K=F_\fl$, normalized by $v(\alpha_\fl)=1$, and let $h$ be the height of the reduction $\bar\phi$ at $\fl$.

\subsection{Inertia at the prime $\fl$}\label{sec:level}

\begin{lemma}\label{lem:conn}
Let $V^+=\{0\}\cup\{x\in\phi[\fl]:v(x)>0\}$. Then $V^+$ is a $G_K$-stable $\F_\fl$-subspace of dimension $h$, its nonzero elements have valuation $1/(Q^h-1)$, and inertia $I_K$ acts trivially on $\phi[\fl]/V^+$.
\end{lemma}
\begin{proof}
Write $\phi_{\alpha_\fl}(X)=\sum_kc_kX^{q^k}$, with $c_0=\alpha_\fl$. By definition~\ref{def:height}, $v(c_k)\ge1$ for $0<q^k<Q^h$, the coefficient of $X^{Q^h}$ is a unit, and so is the leading coefficient. So the Newton polygon of $\phi_{\alpha_\fl}(X)/X$ is the segment from $(0,1)$ to $(Q^h-1,0)$ followed by a horizontal segment. Reduction $\phi[\fl]\to\bar\phi[\fl]$ is $A$-linear and $G_K$-equivariant with kernel $V^+$, and inertia acts trivially on the residue field.
\end{proof}

\begin{lemma}\label{lem:singer}
Assume $Q^h>2$. There are a generator $\omega$ of $\F_{Q^h}^\times$ and a semisimple
$g\in\rhob(I_K)$ whose eigenvalues are $\omega,\omega^Q,\dots,\omega^{Q^{h-1}}$, each with
multiplicity one, and $1$ with multiplicity $r-h$. If $h=r$, then $g$ has order $Q^r-1$.
\end{lemma}
\begin{proof}
Let $\phi_{\alpha_\fl}(X)=\sum_kc_kX^{q^k}$ be as in the proof of Lemma~\ref{lem:conn}, and let
$c\in O_K^\times$ be the coefficient of $X^{Q^h}$. A point $(q^k-1,v(c_k))$ with $0<q^k<Q^h$ lies
strictly above the first segment of the Newton polygon of $\phi_{\alpha_\fl}(X)/X$, since
$v(c_k)\ge1>1-(q^k-1)/(Q^h-1)$. So every root $x$ of $\phi_{\alpha_\fl}(X)$ of valuation
$1/(Q^h-1)$ can be written $x=yu$, where $y^{Q^h-1}=-\alpha_\fl/c$ and $u\equiv1$ modulo the
maximal ideal. Fix $0\ne x_0\in V^+$, and let $\eta(x)$ be the residue of $x/x_0$, with
$\eta(0)=0$. Then:
\begin{itemize}[leftmargin=*]
\item For $0\ne x\in V^+$, write $x=yu$ and $x_0=y_0u_0$ as above. Then $\eta(x)$ is the residue
of $(y/y_0)(u/u_0)$, so $\eta(x)^{Q^h-1}=1$. If $\eta(x)=\eta(x')$ with $x\ne x'$, then
$v(x-x')>v(x_0)$, contradicting Lemma~\ref{lem:conn}. Hence $\eta$ is injective, and by counting cardinalities we know that
$\eta\colon V^+\to\F_{Q^h}$ is bijective.
\item $\eta$ is additive, since $x/x_0$ is integral for $x\in V^+$ and reduction is additive on
integral elements.

\item $\eta(\phi_ax)=\bar a\,\eta(x)$ for $a\in A$, since $\phi_a(x)=ax+\sum_{k\ge1}c_k(a)x^{q^k}$
with $v(x^{q^k})>v(x)$.
\end{itemize}
For $\sigma\in I_K$, $\eta(\sigma x)=\theta(\sigma)\eta(x)$ with $\theta(\sigma)=\eta(\sigma x_0)$,
and $\theta\colon I_K\to\F_{Q^h}^\times$ is a homomorphism. Its image has order
$[K^{\rm ur}(V^+):K^{\rm ur}]\ge Q^h-1$, so $\theta$ is surjective. Choose $\sigma\in I_K$ with
$\theta(\sigma)$ a generator, and let $g=\rhob(\sigma)^{p^m}$, where $p^m$ is at least the order
of the unipotent part of $\rhob(\sigma)$. Then $g$ is semisimple, acts on $V^+\simeq\F_{Q^h}$ as
multiplication by the generator $\omega=\theta(\sigma)^{p^m}$, and acts trivially on
$\phi[\fl]/V^+$. As $\omega$ has degree $h$ over $\F_\fl$, multiplication by $\omega$ on
$\F_{Q^h}$ has the $h$ distinct eigenvalues $\omega^{Q^j}$, $0\le j<h$. If $h=r$, then $g$ has
order $Q^r-1$.
\end{proof}

\begin{lemma}\label{lem:kummer}
Let $\theta\colon I_K\to\F_{Q^h}^\times$ be the character in the proof of Lemma~\ref{lem:singer}.
Then $\theta(\sigma)$ is the residue of $\sigma(\xi)/\xi$ for any $\xi$ with
$\xi^{Q^h-1}=\alpha_\fl$, in particular $\theta$ depends only on $\fl$ and $h$. Moreover
$\Nm_{\F_{Q^h}/\F_\fl}\circ\theta=\chi_C|_{I_K}$, where $\chi_C\colon G_F\to\F_\fl^\times$ is the
character by which $G_F$ acts on $C[\fl]$ for the Carlitz module $C_T=T+\tau$.
\end{lemma}
\begin{proof}
By the proof of Lemma~\ref{lem:singer}, $x_0=yu$ with $y^{Q^h-1}=-\alpha_\fl/c$, where
$c\in O_K^\times$, and $u\equiv1$ modulo the maximal ideal. We write $y=\xi\gamma$ with
$\gamma^{Q^h-1}=-1/c$.
Inertia acts trivially on residues, so the residue of $\sigma(u)/u$ is $1$. As $Q^h-1$ is prime
to $p$ and $c$ is a unit, $K(\gamma)/K$ is unramified, so $\sigma(\gamma)=\gamma$ for
$\sigma\in I_K$. This proves the first claim. Put $m=(Q^h-1)/(Q-1)$. Then $\Nm\circ\theta=\theta^m$,
so $\Nm\circ\theta(\sigma)$ is the residue of $\sigma(\xi^m)/\xi^m$, where
$(\xi^m)^{Q-1}=\alpha_\fl$. The Carlitz module has good reduction at $\fl$, of rank and height $1$,
and $C[\fl]=V^+$. Thus $\chi_C|_{I_K}$ is its character $\theta$, which by the first claim is the
residue of $\sigma(\xi^m)/\xi^m$.
\end{proof}

\begin{theorem}\label{thm:full}
Assume $p\nmid r$ and $Q-1>r$. If $G_\fl\subseteq N$, then $h=r$, $\rhob(I_K)=C$, and $\rhob(G_K)=N=G_\fl$. In particular $\chi_\fl$ is surjective and unramified at $\fl$.
\end{theorem}
\begin{proof}
As $|N|=r(Q^r-1)$ is prime to $p$, $\rhob(I_K)$ is cyclic, generated by some $t$, and $Q^h-1$ divides $\ord t$, since $K(V^+)/K$ has ramification index divisible by $Q^h-1$ (Lemma~\ref{lem:conn}). If $h<r$, then $t$ has eigenvalue $1$ on $\phi[\fl]/V^+$, so $t^r=1$ by Corollary~\ref{cor:eig}\ref{cor:fixed}, and $Q-1\le r$, a contradiction. So $h=r$.

If $t\notin C$ has order $e>1$ in $N/C$, then $t^e$ is multiplication by an element of $\F_{Q^{r/e}}^\times$ (Lemma~\ref{lem:eig}), so $\ord t\le e(Q^{r/e}-1)<Q^r-1$, a contradiction. So $t\in C$ has order $Q^r-1$ and $\langle t\rangle=C$. Write $\rhob(\sigma)=a'{\rm Fr}_E^k$ for a Frobenius lift $\sigma$. Conjugation by it sends $c\cdot$ to $c^{Q^k}\cdot$, and the tame relation [Ser79, Ch.~IV, \S2] gives $c^{Q^k}=c^Q$ for a generator $c$, so $k=1$. Hence $\rhob(G_K)\supseteq\langle C,a'{\rm Fr}_E\rangle=N$.
\end{proof}

\begin{remark}
The hypothesis $Q-1>r$ is used for Theorem~\ref{thm:full}. For $r=2$ and $Q=3$ the method gives no information because in $\mathrm{GL}_2(\F_3)$, two distinct eigenvalues in $\F_3^\times$ always have trace $0$. The trace criterion of Corollary~\ref{cor:eig} detects nothing.
\end{remark}

\begin{theorem}[Kantor dichotomy]\label{thm:kantor}
Let $r$ be prime. If $\phi$ has good supersingular reduction at $\fl$ and $Q^r>2$, then $G_\fl=\mathrm{GL}_r(\F_\fl)$ or $G_\fl\subseteq N$.
\end{theorem}
\begin{proof}
By Lemma~\ref{lem:singer}, $G_\fl$ contains an element of order $Q^r-1$. By Theorem~\ref{thm:singer}, $G_\fl$ has a normal subgroup $\mathrm{GL}_{r/s}(\F_{Q^s})$ with $s\in\{1,r\}$. If $s=1$, then $G_\fl=\mathrm{GL}_r(\F_\fl)$. If $s=r$, $G_\fl$ normalizes a naturally embedded $\mathrm{GL}_1(\F_{Q^r})$, which is a non-split Cartan subgroup, so $G_\fl\subseteq N$ by Lemma~\ref{lem:normalizer}.\end{proof}

\subsection{Good reduction at every finite prime}

\begin{lemma}\label{lem:goodmodel}
$\phi$ has good reduction at every finite prime if and only if it is $F$-isomorphic to some $\phi_T=T+\sum_{0<i<r}g_i\tau^i+\Delta\tau^r$ with $g_i\in A$ and $\Delta\in\F_q^\times$.
\end{lemma}
\begin{proof}
``If'' is clear. Conversely, write $\phi_T=T+\sum_ig_i\tau^i$ with leading coefficient $g_r$. Good reduction at $\fp$ gives $u_\fp\in F_\fp^\times$ such that $u_\fp^{-1}\phi u_\fp$ has integral coefficients and unit leading coefficient, so $v_\fp(u_\fp)=-v_\fp(g_r)/(q^r-1)\in\mathbb Z$. Put $u=\prod_\fp \alpha_\fp^{-v_\fp(g_r)/(q^r-1)}\in F^\times$. Then $u^{-1}\phi u$ has leading coefficient $g_ru^{q^r-1}$, a unit at every finite prime, hence in $\F_q^\times$, and its other coefficients have the same valuations as those of $u_\fp^{-1}\phi u_\fp$, hence lie in $A$.
\end{proof}

\begin{proposition}\label{prop:cft}
Let $\phi$ have good reduction at every finite prime, $p\nmid r$, $Q-1>r$, and $G_\fl\subseteq N$. Then $\chi_\fl$ factors through $\Gal(\F_{q^r}F/F)$. Thus there is $u\in(\mathbb Z/(r))^\times$ such that $\chi_\fl(\mathrm{Frob}_\fp)=u\deg\fp$ for every $\fp\ne\fl$, that $\chi_\fl$ is unramified at $\infty$ with $\chi_\fl(\mathrm{Frob}_\infty)=u$, and that $\gcd(\deg\fl,r)=1$.
\end{proposition}
\begin{proof}
At a prime $\fp\ne\fl$ the torsion $\phi[\fl]$ reduces bijectively, so $\rhob$ is unramified; at $\fl$, $\chi_\fl$ is unramified by Theorem~\ref{thm:full}. So the cyclic extension $M/F$ cut out by $\chi_\fl$ is unramified at every finite place, and tame at $\infty$ because $p\nmid r$. Let $H\subseteq\mathbb A_F^\times$ be its norm group. Then $H$ contains $O_v^\times$ for $v\ne\infty$, and $U^1_\infty$ by [Ser79, Ch.~XV, \S2], since $M/F$ is tame at $\infty$. Since $A$ is a principal ideal domain with $A^\times=\F_q^\times$ and $\deg\infty=1$,
\[
\mathbb A_F^\times\Big/F^\times\Bigl(\prod_{v\ne\infty}O_v^\times\times U^1_\infty\Bigr)\simeq F_\infty^\times/\F_q^\times U^1_\infty\simeq\mathbb Z
\]
via the degree. So $H$ is the group of ideles of degree divisible by $[M:F]=r$, the norm group of $\F_{q^r}F$. The Artin symbol of $v$ acts on $\F_{q^r}$ by $x\mapsto x^{q^{\deg v}}$. Finally, $\fl$ is inert in $\F_{q^r}F$, by Theorem~\ref{thm:full}, exactly when $\gcd(\deg\fl,r)=1$.
\end{proof}

\subsection{Frobenius detection}

\begin{lemma}\label{lem:ss}
Let $\psi$ have rank $r$ over $A/\fp$ with Frobenius polynomial $X^r+a_1X^{r-1}+\dots+a_r$. If $a_1=\dots=a_{r-1}=0$, then $\psi$ is supersingular.
\end{lemma}
\begin{proof}
By Theorem~\ref{thm:frob}, $\pi^r=-\psi_{a_r}=-\epsilon\psi_{\alpha_\fp}$. As $\pi^r=\tau^{r\deg\fp}$, the lowest term of $\psi_{\alpha_\fp}$ has degree $r\deg\fp$, so $h=r$ by Definition~\ref{def:height}.
\end{proof}

\begin{lemma}\label{lem:degone}
Let $\phi$ be as in Lemma~\ref{lem:goodmodel}, and let $a\in\F_q$ with $(T-a)\ne\fl$.
\begin{enumerate}[label=(\alph*)]
\item If $g_i(a)=0$ for $0<i<r$, then the Frobenius polynomial of $\phi$ at $T-a$ is $X^r-\Delta^{-1}(T-a)$.
\item If $\rhob(\mathrm{Frob}_{T-a})$ has characteristic polynomial $X^r-\beta$ for some $\beta\in \F_\fl$, then $g_i(a)=0$ for $0<i<r$.
\item If $p\nmid r$, $Q-1>r$ and $G_\fl\subseteq N$, then the hypothesis of \textup{(b)} holds.
\end{enumerate}
\end{lemma}
\begin{proof}
(a) Since $g_i(a)=0$ for $0<i<r$, the reduction of $\phi$ at $T-a$ is $\bar\phi_T=a+\Delta\tau^r$,
so $\pi=\tau$ satisfies $\pi^r=\Delta^{-1}\bar\phi_{T-a}$. Thus $\pi$ is a root of
$X^r-\Delta^{-1}(T-a)$, which is irreducible over $F$ by Eisenstein's criterion at $T-a$, hence
its minimal polynomial over $F$. By Theorem~\ref{thm:frob}, $\pi$ is also a root of its
Frobenius polynomial, so the minimal polynomial divides it. Both polynomials are monic of degree $r$, so
they are equal.

(b) The characteristic polynomial of $\rhob(\mathrm{Frob}_{T-a})$ is the reduction of the
Frobenius polynomial $X^r+a_1X^{r-1}+\dots+a_r$. Hence $\fl$ divides $a_1,\dots,a_{r-1}$, which
lie in $\F_q$ by Theorem~\ref{thm:frob}; so they vanish, and $\phi$ is supersingular at $T-a$ by
Lemma~\ref{lem:ss}. As $\deg(T-a)=1$, this means that the lowest nonzero term of
$\bar\phi_{T-a}=\sum_{0<i<r}g_i(a)\tau^i+\Delta\tau^r$ is $\Delta\tau^r$
(Definition~\ref{def:height}), that is, $g_i(a)=0$ for $0<i<r$.

(c) By Proposition~\ref{prop:cft}, $\chi_\fl(\mathrm{Frob}_{T-a})=u$ generates $\mathbb Z/(r)$.
So $\rhob(\mathrm{Frob}_{T-a})$ has order $r$ in $N/C$, and by Lemma~\ref{lem:eig} with $e=r$ its
characteristic polynomial is $X^r-\beta$ for some $\beta\in\F_\fl$.
\end{proof}
\section{Monodromy at infinity}\label{sec:inf}

Write $\phi_T=\sum_{i=0}^rg_i\tau^i$ with $g_0=T$, $g_r=\Delta$. Let $v=v_\infty$, $\varpi=1/T$, and let $\sgn(c)\in\F_q^\times$ be the leading coefficient of $c\in F_\infty^\times$ in $\varpi$.

\begin{lemma}\label{lem:latinf}
$G_{F_\infty}$ acts on $\Lambda_\infty\subset F_\infty^{\rm sep}$ through a finite quotient. For $\sigma\in G_{F_\infty}$, the characteristic polynomial $\chi_\sigma$ of $\sigma$ on $\Lambda_\infty$ lies in $\F_q[X]$ and equals that of $\rhob(\sigma)$ for every $\fl$.
\end{lemma}
\begin{proof}
Let $\Lambda_\infty$ be as in Theorem~\ref{thm:anal}. Comparing coefficients in $e(Tz)=\phi_T(e(z))$, where $e=e_{\Lambda_\infty}$, gives $(T^{q^n}-T)e_n$ as a polynomial in $e_0,\dots,e_{n-1}$ and the $g_i$; so $e$ has coefficients in $F_\infty$. For $c\in F_\infty^\times$, Weierstrass preparation [Kob84, Ch.~IV, \S4] applied to $e(cw)$ on the unit disc shows that its zeros are the roots of a polynomial over $F_\infty$, which is separable because $e'=1$. So $\Lambda_\infty\subset F_\infty^{\rm sep}$, it is $G_{F_\infty}$-stable, and being finitely generated, it is acted on through a finite quotient. The map $\lambda\mapsto e(\lambda/\alpha_\fl)$ is a $G_{F_\infty}$-isomorphism $\Lambda_\infty/\alpha_\fl\Lambda_\infty\to\phi[\fl]$. Apply Lemma~\ref{lem:lattice}.
\end{proof}

\subsection{The split case}
For $c\in F_\infty^\times$ put $\kappa_c(\sigma)=\sigma(c^{1/(q-1)})/c^{1/(q-1)}\in\F_q^\times$. Let $\theta=\kappa_\varpi|_{I_\infty}$, and let $\varphi\in G_{F_\infty}$ be a Frobenius lift fixing $\varpi^{1/(q-1)}$; it exists because $F_\infty(\varpi^{1/(q-1)})/F_\infty$ is totally ramified. We say $\phi$ is \emph{split at $\infty$} if all $g_i\ne0$ and every $(q^i,v(g_i))$ is a vertex of the Newton polygon of $\phi_T(X)$. Put $c_i=-g_{i-1}/g_i$ and $\varepsilon_i=v(c_i)$.

\begin{lemma}\label{lem:kappa}
$\kappa_c$ is multiplicative in $c$, and $\kappa_c\equiv1$ if and only if $c\in(F_\infty^\times)^{q-1}=\varpi^{(q-1)\mathbb Z}U^1$. Moreover $\kappa_c|_{I_\infty}=\theta^{v(c)}$, $\theta$ is surjective onto $\F_q^\times$, and $\kappa_c(\varphi)=\sgn(c)$.
\end{lemma}
\begin{proof}
Kummer theory, together with $c=\sgn(c)\varpi^{v(c)}u_1$, where $u_1\in U^1$ has a $(q-1)$-th root in $F_\infty$ and $\sgn(c)^{1/(q-1)}$ is unramified, with $\varphi(s^{1/(q-1)})=s^{q/(q-1)}$. The polynomial $X^{q-1}-\varpi$ is Eisenstein over $F_\infty^{\rm ur}$.
\end{proof}

\begin{proposition}\label{prop:split}
If $\phi$ is split at $\infty$, then $\chi_\sigma=\prod_{i=1}^r(X-\kappa_{c_i}(\sigma))$ for every $\sigma\in G_{F_\infty}$.
\end{proposition}
\begin{proof}
Take $\fl=(T)$ in Lemma~\ref{lem:latinf}. The $i$-th Newton segment of $\phi_T(X)$ has length $q^i-q^{i-1}$ and slope giving root valuation $\nu_i=\varepsilon_i/(q^{i-1}(q-1))$, with $\nu_1>\dots>\nu_r$. The sets $V_i=\{0\}\cup\{x\in\phi[T]:v(x)\ge\nu_i\}$ form a $G_{F_\infty}$-stable flag of $\F_q$-subspaces with one-dimensional graded pieces, on which $\sigma$ acts by scalars $\chi_i(\sigma)\in\F_q^\times$. For $x\in V_i\setminus V_{i-1}$, only the terms $k=i-1,i$ of $\phi_T(x)$ have minimal valuation, so $w=x^{q^{i-1}}$ satisfies $w^{q-1}=c_i(1+\eta)$ with $v(\eta)>0$. By Hensel's lemma and Lemma~\ref{lem:kappa}, $\sigma(w)/w\in\kappa_{c_i}(\sigma)U^1$. On the other hand $\sigma x=\chi_i(\sigma)x+y$ with $v(y)>v(x)$, so $\sigma(w)/w\in\chi_i(\sigma)U^1$. As $\mu_{q-1}\cap U^1=1$, $\chi_i=\kappa_{c_i}$.
\end{proof}

\begin{lemma}\label{lem:split2}
For $\phi_T=T+g\tau+\Delta\tau^2$ with $g\ne0$, $\phi$ is split at $\infty$ if and only if $\deg j>q$, where $j=g^{q+1}/\Delta$.
\end{lemma}
\begin{proof}
The point $(q,v(g))$ lies strictly below the chord from $(1,-1)$ to $(q^2,v(\Delta))$ if and only if $(q+1)v(g)-v(\Delta)<-q$, i.e.\ $v(j)<-q$.
\end{proof}

\subsection{Arbitrary Newton polygons}
The Newton polygon of $\phi_T(X)=\sum_{i=0}^rg_iX^{q^i}$ is the lower convex hull of the points
$(q^i,v(g_i))$ with $g_i\ne0$. Let its vertices be $(q^{i_j},v(g_{i_j}))$ with
$0=i_0<i_1<\dots<i_n=r$, and for $1\le j\le n$ put
\[
d_j=i_j-i_{j-1},\qquad e_j=v(g_{i_{j-1}})-v(g_{i_j}),\qquad
\nu_j=\frac{e_j}{q^{i_j}-q^{i_{j-1}}}.
\]
The $j$-th segment accounts for $q^{i_j}-q^{i_{j-1}}$ roots of $\phi_T(X)$, all of valuation
$\nu_j$, and $\nu_1>\dots>\nu_n$. Let $s_k=\sgn(g_k)$ if $g_k\ne0$ and $(q^k,v(g_k))$ lies on the
Newton polygon, and $s_k=0$ otherwise, and put
\[
R_j(X)=\sum_{m=0}^{d_j}s_{i_{j-1}+m}X^m\in\F_q[X].
\]
Since both endpoints of the $j$-th segment are vertices, $\deg R_j=d_j$ and $R_j(0)\ne0$.

Fix a homomorphism $\mathbb Q\to\bar F_\infty^\times$, $x\mapsto\varpi^x$, with $\varpi^1=\varpi$;
it exists because $\bar F_\infty^\times$ is divisible. Then $v(\varpi^x)=x$. The action of
$G_{F_\infty}$ extends uniquely to $\bar F_\infty$, which is purely inseparable over
$F_\infty^{\rm sep}$. For $\sigma\in I_\infty$ put $\omega(\sigma,x)=\sigma(\varpi^x)/\varpi^x$; it
does not depend on the choice of the homomorphism, since inertia fixes roots of unity. Let
$\varphi_0$ be a Frobenius lift fixing every $\varpi^{1/m}$ with $p\nmid m$; it fixes every
$\varpi^x$.

\begin{lemma}\label{lem:omega}
$x\mapsto\omega(\sigma,x)$ is a homomorphism $\mathbb Q\to\bar\F_q^\times$, trivial on $\mathbb Z$ and for $\sigma$ in wild inertia. If $t$ maps to a topological generator of tame inertia, then $\omega(t,x)=1$ if and only if $x\in\mathbb Z[1/p]$, and $\omega(t,x)\in\F_q^\times$ if and only if $(q-1)x\in\mathbb Z[1/p]$.
\end{lemma}
\begin{proof}
Write $x=a/(bp^k)$ in lowest terms with $p\nmid b$, and put
$\theta_b(\sigma)=\sigma(\varpi^{1/b})/\varpi^{1/b}\in\mu_b$. Since $(\varpi^{1/(bp^k)})^{p^k}=\varpi^{1/b}$
and $p^k$-th roots are unique in characteristic $p$, we get
$\omega(\sigma,x)=\theta_b(\sigma)^{ap^{-k}}$, where $p^{-k}$ denotes an inverse of $p^k$ modulo $b$.
This is trivial on $\mathbb Z$ and for $\sigma$ in wild inertia, which is pro-$p$. By Kummer
theory over $F_\infty^{\rm ur}$, $\theta_b(t)$ is a primitive $b$-th root of unity; as $ap^{-k}$ is
prime to $b$, so is $\omega(t,x)$. Hence $\omega(t,x)=1$ if and only if $b=1$, and
$\omega(t,x)\in\F_q^\times$ if and only if $b\mid q-1$.
\end{proof}

\begin{proposition}\label{prop:general}
Let $V_j=\{0\}\cup\{x\in\phi[T]:v(x)\ge\nu_j\}$, and $\omega_j=\omega(t,\nu_j)$. Then:
\begin{enumerate}[label=(\alph*)]
\item the characteristic polynomial of $\varphi_0$ on $\Lambda_\infty$, hence of $\rhob(\varphi_0)$ for every $\fl$, is $\prod_jR_j(X)/s_{i_j}$;
\item the eigenvalues of $t\in I_\infty$ on $\Lambda_\infty$, hence of $\rhob(t)$, are the $\F_q$-conjugates of the $\omega_j$, each conjugate of $\omega_j$ occurring with multiplicity $d_j/[\F_q(\omega_j):\F_q]$.
\end{enumerate}
\end{proposition}
\begin{proof}
For $x\in V_j\setminus V_{j-1}$ we have $v(x)=\nu_j$. We denote the leading term of $x$ as
$c(x)\varpi^{\nu_j}$ with $c(x)\in\bar\F_q^\times$, and put $c(x)=0$ for $x\in V_{j-1}$. As in
Lemma~\ref{lem:singer}, $c$ is additive with kernel $V_{j-1}$. In $\phi_T(x)=0$, the terms
$g_kx^{q^k}$ of minimal valuation are those with $(q^k,v(g_k))$ on the $j$-th segment, and their
leading terms are $s_kc(x)^{q^k}\varpi^{v(g_k)+q^k\nu_j}$, all with the same exponent. Hence
$c(x)$ is a root of
\[
S_j(c)=\sum_{k=i_{j-1}}^{i_j}s_kc^{q^k}=S'_j\bigl(c^{q^{i_{j-1}}}\bigr),\qquad
S'_j(y)=\sum_{m=0}^{d_j}s_{i_{j-1}+m}\,y^{q^m}.
\]
As $s_{i_{j-1}}\ne0$, $S'_j$ is separable, so $\ker S_j$ has $q^{d_j}$ elements, as does
$V_j/V_{j-1}$. Thus $c$ induces an $\F_q$-linear bijection $V_j/V_{j-1}\to\ker S_j$. Under it,
$\varphi_0$ acts by $c\mapsto c^q$, and $\sigma\in I_\infty$ acts by multiplication by
$\omega(\sigma,\nu_j)$.

(a) Let $\tau$ act on $\bar\F_q$ by $y\mapsto y^q$, making $\bar\F_q$ an $\F_q[\tau]$-module. Then
$S'_j(y)=R_j(\tau)(y)$, and $c\mapsto c^{q^{i_{j-1}}}$ is an $\F_q[\tau]$-isomorphism
$\ker S_j\to\ker S'_j$. Thus the action of $\varphi_0$ on $V_j/V_{j-1}$ is that of $\tau$ on
$\ker S'_j$. This is an $\F_q[\tau]$-module killed by $R_j(\tau)$, of dimension $d_j=\deg R_j$.
Let $f\mid R_j$ be irreducible. As $f(0)\ne0$, because $R_j(0)\ne0$, the additive polynomial
$f(\tau)(y)$ is separable, so its kernel, which lies in $\ker S'_j$, has dimension $\deg f$. The
$f$-primary component of $\ker S'_j$ has the form $\bigoplus_i\F_q[\tau]/(f^{k_i})$, whose
$f$-torsion has dimension $\deg f$ times the number of summands, hence the $f$-primary component is cyclic. Therefore, $\ker S'_j$ is a cyclic $\F_q[\tau]$-module, so
$\ker S'_j\simeq\F_q[\tau]/(m)$ for some monic $m$. As $R_j(\tau)$ kills $\ker S'_j$, $m$ divides
$R_j$, and as both have degree $d_j$, $m=R_j/s_{i_j}$. Hence $\tau$, and so $\varphi_0$, acts on
$V_j/V_{j-1}$ with characteristic polynomial $R_j/s_{i_j}$.

The $V_j$ form a $G_{F_\infty}$-stable flag in $\phi[T]$, so the characteristic polynomial of
$\varphi_0$ on $\phi[T]$ is $\prod_jR_j/s_{i_j}$. By Lemma~\ref{lem:latinf} with $\fl=(T)$, this is
also its characteristic polynomial on $\Lambda_\infty$, and hence on $\phi[\fl]$ for every $\fl$.

(b) Under the bijection $V_j/V_{j-1}\to\ker S_j$, the element $t$ acts by multiplication by
$\omega_j\in\bar\F_q^\times$. So $\ker S_j$, being an $\F_q$-subspace of $\bar\F_q$ stable under
multiplication by $\omega_j$, is a vector space over $\F_q[\omega_j]=\F_q(\omega_j)$, of dimension
$n_j=d_j/[\F_q(\omega_j):\F_q]$. Multiplication by $\omega_j$ on $\ker S_j$ has characteristic polynomial
$f_j^{\,n_j}$, where $f_j$ is the minimal polynomial of $\omega_j$ over $\F_q$. As in (a), the
characteristic polynomial of $t$ on $\phi[T]$, hence on $\Lambda_\infty$ and on $\phi[\fl]$ for
every $\fl$ by Lemma~\ref{lem:latinf}, is $\prod_jf_j^{\,n_j}$. Its roots are the
$\F_q$-conjugates of the $\omega_j$, each conjugate of $\omega_j$ occurring with multiplicity $n_j$.\end{proof}

\section{Non-split Cartan images}\label{sec:good}

\begin{proposition}[Congruence with the CM module]\label{prop:congruence}
Let $p\nmid r$, let $\phi_T=T+\sum_{0<i<r}g_i\tau^i+\Delta\tau^r$ with $g_i\in A$ and $\Delta\in\F_q^\times$, and put $\psi=T+\Delta\tau^r$. If $G_\fl\subseteq N$ for some $\fl$ with $Q-1>r$, then $\gcd(\deg\fl,r)=1$ and $\bar\rho_{\phi,\fl}\simeq\bar\rho_{\psi,\fl}$.
\end{proposition}
\begin{proof}
By Proposition~\ref{prop:cft}, $\gcd(\deg\fl,r)=1$. The constants $\F_{q^r}$ commute with $\psi_T$, and $\End_{\bar F}(\psi)$ is an order in a field of degree at most $r$ over $F$; so $\End_{\bar F}(\psi)=\F_{q^r}[T]$, the maximal order of $\F_{q^r}F$, in which $\fl$ is inert. By Lemma~\ref{lem:cm}, $\psi$ also has $G_\fl\subseteq N$. Put $F'=\F_{q^r}F$. For both modules, Theorem~\ref{thm:full} gives $h=r$ and $\rho(I_K)=C$, and Proposition~\ref{prop:cft} shows that $\chi_\fl$ has kernel $G_{F'}$.

Fix an embedding $F^{\rm sep}\subset K^{\rm sep}$, and let $\eta_\phi\colon\phi[\fl]\to\F_{Q^r}$ and $\eta_\psi\colon\psi[\fl]\to\F_{Q^r}$ be the $\F_\fl$-linear bijections of Lemma~\ref{lem:singer}, with characters $\theta_\phi,\theta_\psi\colon I_K\to\F_{Q^r}^\times$. By Lemma~\ref{lem:kummer}, $\theta_\phi=\theta_\psi$.

So $\eta_\phi$ and $\eta_\psi$ carry $\rho(I_K)=C$ to multiplication by $\F_{Q^r}^\times$, and $\rho(G_{F'})\subseteq C$ defines characters $\lambda_\phi,\lambda_\psi\colon G_{F'}\to\F_{Q^r}^\times$, both equal to $\theta=\theta_\phi=\theta_\psi$ on $I_K$. The character $\mu=\lambda_\phi\lambda_\psi^{-1}$ is unramified at every finite place of $F'$: away from $\fl$ by good reduction, and at the place above $\fl$ because $F'/F$ is unramified there. It is tame at $\infty$. Since $\F_{q^r}[T]$ is a principal ideal domain with unit group $\F_{q^r}^\times$ and $\infty$ has degree one in $F'$, the argument of Proposition~\ref{prop:cft} shows that $\mu$ factors through $\Gal(\bar\F_qF'/F')\simeq\hat{\mathbb Z}$, topologically generated by $x\mapsto x^{q^r}$.

Choose $a\in\F_q$ with $(T-a)\ne\fl$, and a Frobenius $\sigma\in G_F$ at $T-a$. Then $\sigma^r\in G_{F'}$ acts on $\bar\F_q$ by $x\mapsto x^{q^r}$. By Lemma~\ref{lem:degone}, for both modules $\rho(\sigma)$ has characteristic polynomial $X^r-\Delta^{-1}(T-a)$ modulo $\fl$, and by Lemma~\ref{lem:eig} $\rho(\sigma)^r$ is the scalar $\Delta^{-1}(T-a)$. Hence $\mu(\sigma^r)=1$, so $\mu=1$ and $\lambda_\phi=\lambda_\psi$.

Finally, let $s\in G_F$ map to a generator of $\Gal(F'/F)$. Conjugation by $\rho(s)$ acts on $C$ by $c\mapsto c^{Q^i}$, where $i$ is determined by $\lambda(sxs^{-1})=\lambda(x)^{Q^i}$ for $x\in G_{F'}$; since $\lambda_\phi=\lambda_\psi$ is surjective on $I_K$, $i$ is the same for both modules, and $\gcd(i,r)=1$. Write $\rho_\phi(s)=\alpha {\rm Fr}_E^i$ and $\rho_\psi(s)=\alpha'{\rm Fr}_E^i$. Then $\Nm_{E/\F_\fl}(\alpha)=\lambda(s^r)=\Nm_{E/\F_\fl}(\alpha')$. As ${\rm Fr}_E^i$ generates
$\Gal(E/\F_\fl)$, Hilbert's Theorem~90 gives $b\in E^\times$ such that $\alpha'=\alpha\,b/{\rm Fr}_E^i(b)$.
Conjugation by $b\in C$ fixes $\rho(G_{F'})\subseteq C$, and
$b\,(\alpha{\rm Fr}_E^i)\,b^{-1}=\alpha\,b/{\rm Fr}_E^i(b)\,{\rm Fr}_E^i=\rho_\psi(s)$. As $G_F$ is generated by $G_{F'}$ and $s$, conjugation by $b$ gives the desired isomorphism
$\bar\rho_{\phi,\fl}\simeq\bar\rho_{\psi,\fl}$.
\end{proof}

\begin{proof}[Proof of Theorem~\ref{thm:B}]
Use the model of Lemma~\ref{lem:goodmodel}, and let $\psi=T+\Delta\tau^r$. Let $t\in I_\infty$ map to a topological generator of tame inertia. The Newton polygon of $\psi_T(X)$ is the single segment from $(1,-1)$ to $(q^r,0)$, with $\nu_1=-1/(q^r-1)$. By Lemma~\ref{lem:omega}, $\omega(t,\nu_1)$ is a primitive $(q^r-1)$-th root of unity, of degree $r$ over $\F_q$. So by Proposition~\ref{prop:general}(b), $t$ has an eigenvalue of degree $r$ over $\F_q$ on $\Lambda_\infty(\psi)$.

By Proposition~\ref{prop:congruence}, $\bar\rho_{\phi,\fl}(t)$ and $\bar\rho_{\psi,\fl}(t)$ are conjugate. By Lemma~\ref{lem:latinf}, their characteristic polynomials are the reductions of those of $t$ on $\Lambda_\infty(\phi)$ and $\Lambda_\infty(\psi)$, which lie in $\F_q[X]$; hence these are equal. By Proposition~\ref{prop:general}(b), an eigenvalue of $t$ on $\Lambda_\infty(\phi)$ coming from the $j$-th segment has degree at most $d_j$ over $\F_q$. So some segment has $d_j=r$, and the Newton polygon of $\phi_T(X)$ is a single segment. Then $v_\infty(g_i)\ge-1+(q^i-1)/(q^r-1)>-1$, so $g_i\in\F_q$, and Lemma~\ref{lem:degone} gives $g_i=0$.

Conversely, $\End_{\bar F}(T+\Delta\tau^r)=\F_{q^r}[T]$ as in the proof of Proposition~\ref{prop:congruence}, and $\fl$ is inert in $\F_{q^r}F$ exactly when $\gcd(\deg\fl,r)=1$; apply Lemma~\ref{lem:cm}.
\end{proof}

\begin{corollary}\label{thm:goodrank2}
Let $q$ be odd and let $\phi$ have rank $2$, good reduction at every finite prime, and $j(\phi)\ne0$. Then $G_\fl\not\subseteq N$ for every $\fl$ with $Q>3$.
\end{corollary}
\begin{proof}
Apply Theorem~\ref{thm:B} with $r=2$: here $p\nmid2$, $Q-1>2$, and $j(\phi)\ne0$ means $\phi\not\simeq T+\Delta\tau^2$.
\end{proof}

\begin{remark}\label{rem:cm}
Let $r$ be a prime with $p\nmid r$. A Drinfeld module $\phi$ of rank $r$ with good reduction at every
finite prime has complex multiplication if and only if $\phi\simeq T+\Delta\tau^r$. Thus
Theorem~\ref{thm:C} concerns exactly the modules without complex multiplication. Indeed, if
$\End_{\bar F}(\phi)$ is an order in a field $K$ of degree $r$ over $F$, then $K/F$ is separable,
and the Galois group of its Galois closure contains an $r$-cycle, being transitive of prime
degree $r$. By Chebotarev's theorem, infinitely many $\fl$ are inert in $K$, so
$G_\fl\subseteq N$ for some $\fl$ with $Q-1>r$ by Lemma~\ref{lem:cm}, and Theorem~\ref{thm:B}
applies.
\end{remark}

\section{Prime rank: the remaining Aschbacher classes}\label{sec:prime}

Throughout this section $\chi_C\colon G_F\to \F_\fl^\times$ is the character of Lemma~\ref{lem:kummer}. It is unramified outside $\fl\infty$, and $\chi_C(\mathrm{Frob}_\fp)\equiv \alpha_\fp\pmod\fl$ for every $\fp\ne\fl$ [Ros02, Ch.~12]. Recall that $B_r=\max_{1\le d\le r/2}\binom rd^2(1+d/r)$.

\subsection{Reducible images}

\begin{proposition}\label{prop:irr}
Let $r\ge2$, let $\phi$ have rank $r$ and good reduction at every finite prime, and let $\deg\fl>B_r$. Then $\rhob$ is irreducible.
\end{proposition}
\begin{proof}
Use the model of Lemma~\ref{lem:goodmodel}. Suppose $0\ne V\subsetneq\phi[\fl]$ is $G_F$-stable. Let $U$ be $V$ or $\phi[\fl]/V$, whichever has dimension $d\le r/2$, and put $\chi=\det U\colon G_F\to \F_\fl^\times$.

\emph{Step 1: $\chi=\chi_C^{\,e}\varepsilon$ with $e\in\{0,1\}$ and $\varepsilon$ a character of $\Gal(\bar\F_qF/F)$.} The character $\chi$ is unramified at every $\fp\ne\fl$, and tame at $\infty$ because its values have order prime to $p$. Let $h$ and $V^+$ be as in Lemma~\ref{lem:conn}. By the proof of Lemma~\ref{lem:singer}, $I_K$ acts on $V^+\simeq\F_{Q^h}$ by multiplication through the surjection $\theta\colon I_K\to\F_{Q^h}^\times$, so $0$ and $V^+$ are the only $I_K$-stable subspaces of $V^+$. As $I_K$ acts trivially on $\phi[\fl]/V^+$, the $I_K$-composition factors of $U$ are $V^+$, at most once, and trivial ones. Hence $\chi|_{I_K}=(\Nm\circ\theta)^e$ with $e\in\{0,1\}$ and $\Nm=\Nm_{\F_{Q^h}/\F_\fl}$, and $\Nm\circ\theta=\chi_C|_{I_K}$ by Lemma~\ref{lem:kummer}. So $\chi\chi_C^{-e}$ is unramified at every finite place and tame at $\infty$, and the argument of Proposition~\ref{prop:cft} shows that it factors through $\Gal(\bar\F_qF/F)$.

\emph{Step 2: a congruence.} Choose $a\ne b$ in $\F_q$; as $\deg\fl>1$, the primes $T-a$ and $T-b$ differ from $\fl$. Let $\lambda_1,\dots,\lambda_r$ and $\mu_1,\dots,\mu_r$ be the roots of the Frobenius polynomials $P_a$ and $P_b$ of $\phi$ at $T-a$ and $T-b$ (Theorem~\ref{thm:frob}) in a finite extension $L/F$, let $O_L$ be the integral closure of $A$ in $L$, and let $\fP$ be a prime of $O_L$ above $\fl$. The characteristic polynomial of $\rhob(\mathrm{Frob}_{T-a})$ is $P_a\bmod\fl$, and that of its action on $U$ divides it. So there is $S\subseteq\{1,\dots,r\}$ with $|S|=d$ and $\det U(\mathrm{Frob}_{T-a})\equiv\lambda_S:=\prod_{i\in S}\lambda_i\pmod\fP$, and likewise $S'$ and $\mu_{S'}$ for $T-b$. Both Frobenius elements act on $\bar\F_q$ by $x\mapsto x^q$, so Step~1 gives $\lambda_S\equiv(T-a)^e\varepsilon_0$ and $\mu_{S'}\equiv(T-b)^e\varepsilon_0\pmod\fP$ for the same $\varepsilon_0\in \F_\fl^\times$. Hence $\fl$ divides
\[
R=\prod_{|S|=|S'|=d}\bigl(\lambda_S(T-b)^e-\mu_{S'}(T-a)^e\bigr),
\]
which lies in $A$, being symmetric in the $\lambda_i$ and in the $\mu_j$ separately.

\emph{Step 3: $R\ne0$ and $\deg R\le B_r$.} By Theorem~\ref{thm:frob}, the $\infty$-adic Newton polygons of $P_a$ and $P_b$ are single segments, so $|\lambda_i|_w=|\mu_j|_w=q^{1/r}$ for every place $w$ of $L$ above $\infty$, where $|\cdot|_w$ extends $|\cdot|_\infty$. Since $\prod_i\lambda_i\in\F_q^\times(T-a)$ and $\prod_j\mu_j\in\F_q^\times(T-b)$, the ideal $\lambda_SO_L$ is supported above $T-a$ and $\mu_{S'}O_L$ above $T-b$. If a factor of $R$ vanishes, then $x=\mu_{S'}/(T-b)^e=\lambda_S/(T-a)^e$ has valuation $0$ at every finite place of $L$, while $|x|_w=q^{d/r-e}\ne1$ for every $w\mid\infty$, as $0<d<r$. This contradicts the product formula, so $R\ne0$. Each factor of $R$ has $|\cdot|_w\le q^{d/r+e}\le q^{1+d/r}$, so $\deg R\le\binom rd^2(1+d/r)\le B_r<\deg\fl$, which contradicts $\fl\mid R$.
\end{proof}

\subsection{Imprimitive images}

\begin{proposition}\label{prop:mono}
Let $r$ be a prime with $p>r$, let $\phi_T=T+\sum_{0<i<r}g_i\tau^i+\Delta\tau^r$ with $g_i\in A$ and $\Delta\in\F_q^\times$, put $\psi=T+\Delta\tau^r$, and let $Q-1>r$. Suppose $G_\fl$ is irreducible and preserves a decomposition $\phi[\fl]=L_1\oplus\dots\oplus L_r$ into lines. Then $r\mid\deg\fl$, $\phi$ has ordinary reduction at $\fl$, and $\phi=\psi$. Conversely, if $r\mid\deg\fl$, then $G_\fl(\psi)$ preserves a decomposition of $\psi[\fl]$ into $r$ lines that it permutes transitively.
\end{proposition}
\begin{proof}
Let $\pi\colon G_\fl\to S_r$ be the action on $\{L_1,\dots,L_r\}$, which is transitive since $G_\fl$ is irreducible, and choose $0\ne x_i\in L_i$. For $y\in G_\fl$, a cycle of $\pi(y)$ of length $c$ spans a $y$-stable subspace with a cyclic vector, on which $y$ has minimal and characteristic polynomial $X^c-\beta$ for some $\beta\in \F_\fl^\times$. In particular each eigenvalue of $y$ on it has a one-dimensional eigenspace there.

\emph{Step 1: inertia at $\fl$.} Let $g$ be as in Lemma~\ref{lem:singer}. As $g$ is semisimple, $X^c-\beta$ is separable for every cycle of $\pi(g)$, so the eigenvalues of $g$ on the cycle are $c$ distinct elements whose ratios lie in $\mu_c$. The ratio of two distinct eigenvalues of $g$ is $\omega^{\pm Q^j}$, of order $Q^h-1$, or $\omega^{Q^j-Q^k}$ with $j\ne k$, of order $(Q^h-1)/(Q^{\gcd(h,j-k)}-1)\ge Q$; in either case the order exceeds $r\ge c$. So $\pi(g)=1$, $g$ is diagonal in the basis $(x_i)$, $\omega\in \F_\fl$, and $h=1$. After renumbering, $L_1=V^+$ is the $\omega$-eigenspace of $g$, and $g$ is trivial on $L_i$ for $i\ge2$.

By Lemma~\ref{lem:conn}, $\rhob(I_K)$ stabilizes $V^+$ and acts trivially on $\phi[\fl]/V^+$, so every unipotent $u\in\rhob(I_K)$ has $\operatorname{rank}(u-1)\le1$. A cycle of $\pi(u)$ of length $c\ge2$ has $c$ a power of $p$, so $c\ge p\ge3$, and contributes at least $c-1\ge2$ to $\operatorname{rank}(u-1)$. Hence $\pi(u)=1$, and $u$, being diagonal and unipotent, is $1$. So the action on $V^+$ defines a homomorphism $\rhob(I_K)\to \F_\fl^\times$ with unipotent, hence trivial, kernel. As $g$ has order $Q-1$, we get $\rhob(I_K)=\langle g\rangle$ and $\pi(\rhob(I_K))=1$.

\emph{Step 2: the permutation action factors through a constant-field extension.} The homomorphism $\pi\circ\rhob$ is unramified at every finite prime, by good reduction and Step~1, and tame at $\infty$ because $r!$ is prime to $p$. Let $M$ be its fixed field, $\mathbb F$ the constant field of $M$, and $n=[M:\mathbb F(T)]$. The place $\infty$ of $\mathbb F(T)$ has degree one, so the places $P$ of $M$ above it satisfy $\sum_Pe_P\deg P=n$, and $M/\mathbb F(T)$ is unramified at all other places. By the Hurwitz genus formula and Dedekind's different theorem [Sti09, Thms.~3.4.13, 3.5.1],
\[
2g_M-2=-2n+\sum_{P\mid\infty}(e_P-1)\deg P\le-n-1,
\]
so $n=1$. Hence $\pi(G_\fl)\simeq\Gal(\mathbb F/\F_q)$ is cyclic and transitive, so it is regular of order $r$, and $\pi\circ\rhob$ factors through $\Gal(F'/F)$, $F'=\F_{q^r}F$, with kernel $G_{F'}$.

\emph{Step 3: Frobenius at degree one.} Let $a\in\F_q$ with $(T-a)\ne\fl$, and let $\sigma$ be a Frobenius at $T-a$. Its image generates $\Gal(F'/F)$, so $\pi(\rhob(\sigma))$ is an $r$-cycle, $\rhob(\sigma)$ has characteristic polynomial $X^r-\beta$, and $\rhob(\sigma)^r=\beta$. By Lemma~\ref{lem:degone}, $g_i(a)=0$ for $0<i<r$ and $\beta\equiv\Delta^{-1}(T-a)\pmod\fl$.

\emph{Step 4: $r\mid\deg\fl$.} Otherwise $\fl$ is inert in $F'$, so the decomposition group $D\supseteq I_K$ at $\fl$ maps onto $\Gal(F'/F)$. Choose $s\in D$ mapping to a generator; then $\rhob(s)L_1=L_k$ with $k\ne1$. For $x\in I_K$ with $\rhob(x)=g$, the element $sxs^{-1}\in I_K$ acts on $L_k$ by $\omega\ne1$, whereas every element of $\rhob(I_K)=\langle g\rangle$ is trivial on $L_k$. So $r\mid\deg\fl$, and $\fl$ splits completely in $F'$.

\emph{Step 5: the converse.} Let $r\mid\deg\fl$. As in the proof of Proposition~\ref{prop:congruence}, $\End_{\bar F}(\psi)=A':=\F_{q^r}[T]$, with all endomorphisms defined over $F'$, and $\fl A'=\fL_1\cdots\fL_r$ with $A'/\fL_i\simeq \F_\fl$. An endomorphism killing $\psi[\fl]$ is right divisible by $\psi_{\alpha_\fl}$ in $\bar F\{\tau\}$, and the quotient again commutes with $\psi_T$; so $A'/\fl A'\simeq \F_\fl^r$ acts faithfully on $\psi[\fl]$, and $\psi[\fl]=\bigoplus_i\psi[\fL_i]$ with each $\psi[\fL_i]$ a line. The group $G_{F'}$ preserves each line, $\sigma\in G_F$ maps $\psi[\fL_i]$ to $\psi[\sigma(\fL_i)]$, and $\Gal(F'/F)$ permutes the $\fL_i$ simply transitively.

\emph{Step 6: comparison with $\psi$.} By Step~4 and Step~5, Steps~1--3 also apply to $\psi$; Step~1 does not use irreducibility, and the permutation action of $G_F$ on the lines $\psi[\fL_i]$ factors through $\Gal(F'/F)$. Let $\lambda_\phi,\lambda_\psi\colon G_{F'}\to \F_\fl^\times$ be the characters on the lines $V^+_\phi=L_1$ and $V^+_\psi$. Since the permutation actions are regular, $\bar\rho_{\phi,\fl}\simeq\mathrm{Ind}_{G_{F'}}^{G_F}\lambda_\phi$ and $\bar\rho_{\psi,\fl}\simeq\mathrm{Ind}_{G_{F'}}^{G_F}\lambda_\psi$.

The inertia groups of $F^{\rm sep}$ above $\fl$ are the conjugates $\tau I_K\tau^{-1}$, $\tau\in G_F$; they lie in $G_{F'}$, and $\tau I_K\tau^{-1}$ lies above the same place of $F'$ as $I_K$ if and only if $\tau\in G_{F'}$, since $\fl$ splits completely in $F'$. For $x\in I_K$, $\lambda_\phi(\tau x\tau^{-1})$ is the eigenvalue of $\rhob(x)$ on $\rhob(\tau)^{-1}L_1$, which is $\theta(x)$ if $\tau\in G_{F'}$ and $1$ otherwise. So $\lambda_\phi$ is ramified above $\fl$ only at the place below our fixed place, where it restricts to $\theta$ on $I_K$; the same holds for $\lambda_\psi$, with the same $\theta$ by Lemma~\ref{lem:kummer}. Hence $\mu=\lambda_\phi\lambda_\psi^{-1}$ is unramified at every finite place of $F'$, and tame at $\infty$. Since $A'$ is a principal ideal domain with $A'^\times=\F_{q^r}^\times$ and $\infty$ has degree one in $F'$, the argument of Proposition~\ref{prop:cft} shows that $\mu$ factors through $\Gal(\bar\F_qF'/F')$, which is topologically generated by the image of $\sigma^r$ for a Frobenius $\sigma$ at $T-a$. By Step~3 for both modules, using Lemma~\ref{lem:degone}(a) for $\psi$, $\bar\rho_{\phi,\fl}(\sigma)^r$ and $\bar\rho_{\psi,\fl}(\sigma)^r$ are both the scalar $\Delta^{-1}(T-a)$. So $\mu(\sigma^r)=1$, $\mu=1$, and $\bar\rho_{\phi,\fl}\simeq\bar\rho_{\psi,\fl}$.

Finally, the proof of Theorem~\ref{thm:B}, with this isomorphism in place of Proposition~\ref{prop:congruence} and Step~3 in place of Lemma~\ref{lem:degone}, shows that all $g_i=0$.
\end{proof}

\subsection{Primes of non-supersingular reduction}

\begin{lemma}\label{lem:ordinary}
Let $r\ge3$ be prime, let $\phi$ have good reduction of height $h<r$ at $\fl$, and let $Q-1>r^3(r^2-1)$. Then $G_\fl$ is contained in none of the following subgroups of $\mathrm{GL}_{\F_\fl}(\phi[\fl])$:
\begin{enumerate}[label=(\alph*)]
\item $\F_\fl^\times\cdot\mathrm{GL}_r(k_0)$, for some basis and some proper subfield $k_0\subsetneq \F_\fl$;
\item the group of elements preserving, up to a scalar, a nondegenerate symmetric bilinear form, or a nondegenerate hermitian form with respect to an automorphism of order $2$ of $\F_\fl$;
\item the normalizer of an absolutely irreducible extraspecial subgroup of order $r^3$.
\end{enumerate}
\end{lemma}
\begin{proof}
Let $g$ be as in Lemma~\ref{lem:singer}. Its eigenvalues are $1$, with multiplicity $r-h\ge1$, and the $h$ distinct conjugates $\omega^{Q^j}$, $0\le j<h$, of a generator $\omega$ of $\F_{Q^h}^\times$, none equal to $1$.

(a) Write $g=zg_0$ with $z\in \F_\fl^\times$ and $g_0\in\mathrm{GL}_r(k_0)$, and let $Q_0=\#k_0$. The eigenvalue multiset of $g_0$, consisting of $z^{-1}$ with multiplicity $r-h$ and the $z^{-1}\omega^{Q^j}$, is stable under $x\mapsto x^{Q_0}$. If $z^{-Q_0}\ne z^{-1}$, then $r-h=1$, since otherwise $z^{-1}$ is the only eigenvalue of multiplicity greater than one, and $z^{-Q_0}=z^{-1}\omega^{Q^j}$ for some $j$, so $\omega^{Q^j}\in \F_\fl$, $h=1$ and $r=2$, which is excluded. So $z\in k_0$, and $\{\omega^{Q^j}\}$ is stable under $x\mapsto x^{Q_0}$. But the orbit of $\omega$ under this map has $[k_0(\omega):k_0]=[\F_{Q^h}:k_0]>h$ elements.

(b) Let $g$ preserve the form up to $\nu\in \F_\fl^\times$, and put $Q_0=1$ in the symmetric case and $Q_0=\sqrt Q$ in the hermitian case. Then $g^{-1}$ is conjugate to $\nu^{-1}\bar g^{\,t}$, where $\bar g$ is $g$ with $x\mapsto x^{Q_0}$ applied to its entries, so the eigenvalue multiset of $g$ is stable under $\lambda\mapsto\nu\lambda^{-Q_0}$. This map sends $1$ to $\nu$. If $r-h\ge2$, then $1$ is the only eigenvalue of multiplicity greater than one, so $\nu=1$. If $r-h=1$, then $h\ge2$, so $1$ is the only eigenvalue in $\F_\fl$, and $\nu\in \F_\fl$ is an eigenvalue; again $\nu=1$. Hence $\omega^{-Q_0}$ is an eigenvalue different from $1$, so $\omega^{Q^j+Q_0}=1$ for some $j<h$. But $0<Q^j+Q_0\le Q^{h-1}+\sqrt Q<Q^h-1$.

(c) The image in $\mathrm{PGL}_r(\F_\fl)$ of such a normalizer is an extension of $(\mathbb Z/(r))^2$ by a subgroup of $\mathrm{Sp}_2(\F_r)$ [KL90, \S4.6], so it has order at most $r^3(r^2-1)$. If $g^m$ is scalar, then $g^m=1$, as $1$ is an eigenvalue of $g$. So the image of $g$ in $\mathrm{PGL}_r(\F_\fl)$ has order $Q^h-1\ge Q-1>r^3(r^2-1)$.
\end{proof}

\begin{proof}[Proof of Theorem~\ref{thm:C}]
(a) Combine Theorem~\ref{thm:kantor} with Theorem~\ref{thm:B}; here $r\ne p$ and $Q-1>r$ suffice.

(b) Use the model of Lemma~\ref{lem:goodmodel}, so that $\phi\ne\psi=T+\Delta\tau^r$. Since $B_r\ge r^2+r$, we have $\deg\fl\ge r^2+r+1$, hence $Q\ge2^{r^2+r+1}>r^5+1$. In particular, $Q-1>r^3(r^2-1)$ and $Q-1>r$. By Proposition~\ref{prop:irr}, $\rhob$ is irreducible. If the reduction at $\fl$ is supersingular, apply (a). Otherwise the reduction has height $h<r$. Suppose $G_\fl\ne\mathrm{GL}_r(\F_\fl)$.
By Theorem~\ref{thm:det}, $\det\rhob$ is the representation attached to $T+(-1)^{r-1}\Delta\tau$,
which is surjective since $\Delta\in\F_q^\times$. If $G_\fl\supseteq\mathrm{SL}_r(\F_\fl)$, then
$G_\fl=\mathrm{GL}_r(\F_\fl)$. Thus $G_\fl$ is a proper subgroup not containing
$\mathrm{SL}_r(\F_\fl)$. Let $M$ be a maximal subgroup of $\mathrm{GL}_r(\F_\fl)$ containing
$G_\fl$. Then $M\not\supseteq\mathrm{SL}_r(\F_\fl)$. By Aschbacher's theorem [Asc84], [KL90, Main Theorem], $M$ is a member of one of the classes
$\mathcal C_1,\dots,\mathcal C_8$ or of $\mathcal S$. As $r$ is an odd prime, the classes
$\mathcal C_4$ and $\mathcal C_7$ are empty, $\mathcal C_1$ consists of reducible subgroups,
$\mathcal C_2$ of stabilizers of decompositions into $r$ lines, $\mathcal C_3$ of conjugates of
$N$, and $\mathcal C_5$, $\mathcal C_6$, $\mathcal C_8$ of the groups in Lemma~\ref{lem:ordinary}
[KL90, Ch.~4]. These are excluded by Proposition~\ref{prop:irr}, Proposition~\ref{prop:mono},
Theorem~\ref{thm:full} (which would give $h=r$) and Lemma~\ref{lem:ordinary}, respectively.
Hence $M\in\mathcal S$.

(c) Here $B_3=12$, so $Q\ge2^{13}$. Let $M$ be as in (b), and let $Z$ be the group of non-zero scalar matrices. If
$Z\not\subseteq M$, then $MZ=\mathrm{GL}_3(\F_\fl)$ by maximality, so
$\mathrm{SL}_3(\F_\fl)=[MZ,MZ]=[M,M]\subseteq M$, here $[\,\cdot\,,\cdot\,]$ denotes the
commutator subgroup. Thus we get a contradiction because $M\not\supseteq\mathrm{SL}_3(\F_\fl)$. Hence $Z\subset M$, which implies $M/Z$ is a maximal
subgroup of $\mathrm{PGL}_3(\F_\fl)$ not containing $\mathrm{PSL}_3(\F_\fl)$, of class $\mathcal S$.
By [BHR13, Table~8.4], $M/Z$ normalizes $KZ/Z\simeq K/Z(K)$ for a quasisimple, absolutely
irreducible $K\le\mathrm{SL}_3(\F_\fl)$ with $K/Z(K)\simeq A_6$ or $\mathrm{PSL}_2(\F_7)$. An
element of $\mathrm{GL}_3(\F_\fl)$ centralizing $K$ modulo scalars defines a homomorphism from
$K$ to the scalars, trivial as $K$ is perfect, so it centralizes $K$ and is scalar by Schur's
lemma. So $M/Z$ embeds in $\mathrm{Aut}(A_6)$ or $\mathrm{Aut}(\mathrm{PSL}_2(\F_7))$, which are of orders
$1440$ and $336$. But the image of the element $g$ of Lemma~\ref{lem:singer} in
$\mathrm{PGL}_3(\F_\fl)$ has order $Q^h-1\ge2^{13}-1$, as in the proof of
Lemma~\ref{lem:ordinary}(c). This contradiction shows $G_\fl=\mathrm{GL}_3(\F_\fl)$.
\end{proof}

\begin{remark}
\begin{enumerate}
\item Theorem~\ref{thm:C} reduces uniform surjectivity in prime rank $r\ge5$, with $p>r$, to
Aschbacher's class $\mathcal S$ at non-supersingular primes. For $r=3$ the members of
$\mathcal S$ are listed in [BHR13, Table~8.4]. Their images in $\mathrm{PGL}_3$ have order at
most $1440$, and Theorem~\ref{thm:C}(c) excludes them using the inertia element of
Lemma~\ref{lem:singer}.

\item The bound $B_r$ comes from Proposition~\ref{prop:irr}. The other steps only need $Q$ to be
large in terms of $r$. It is not optimal: for $r=2$ it gives $\deg\fl\ge7$, whereas
Theorem~\ref{thm:isog} gives $\deg\fl\ge3$.

\item The hypothesis $p>r$ is used only in Proposition~\ref{prop:mono}: it makes the permutation
action on the lines tame at $\infty$, and it makes $p$ odd in Step~1. Elsewhere $p\nmid r$
suffices.
\end{enumerate}
\end{remark}

\section{Rank two: uniform surjectivity}\label{sec:rank2}

In this section $q$ is odd. For $\phi$ with good reduction at every finite prime we use the model
of Lemma~\ref{lem:goodmodel}, $\phi_T=T+g\tau+\Delta\tau^2$ with $g\in A$ and $\Delta\in\F_q^\times$,
and put $j=g^{q+1}/\Delta$.

\begin{lemma}\label{lem:inertl}
If $\phi$ has good reduction at $\fl$, then $\rhob(I_{F_\fl})$ contains a semisimple element of $p'$-order whose image in $\mathrm{PGL}_2(\F_\fl)$ has order $Q-1$ if the reduction is ordinary, and $Q+1$ if it is supersingular.
\end{lemma}
\begin{proof}
Lemma~\ref{lem:singer} gives eigenvalues $(\omega,1)$ with $\ord\omega=Q-1$, respectively $(\omega,\omega^Q)$ with $\ord\omega=Q^2-1$, whose ratio $\omega^{Q-1}$ has order $Q+1$.
\end{proof}

\begin{lemma}\label{lem:notcm}
If $\phi$ has good reduction at every finite prime, then $\phi$ has complex multiplication if and only if $j=0$.
\end{lemma}
\begin{proof}
If $j=0$, the constants $\F_{q^2}$ commute with $T+\Delta\tau^2$. Conversely, if $\End_{\bar F}(\phi)$ is an order in an imaginary quadratic field, Lemma~\ref{lem:cm} gives $G_\fl\subseteq N$ for infinitely many $\fl$, so $j=0$ by Corollary~\ref{thm:goodrank2}.
\end{proof}

\begin{proposition}\label{prop:split-good}
Let $\phi$ have good reduction at every finite prime, $j\ne0$, and $\deg\fl\ge3$. Then $G_\fl\not\subseteq N_{\rm s}$.
\end{proposition}
\begin{proof}
Suppose $G_\fl\subseteq N_{\rm s}$. By Lemma~\ref{lem:notcm}, $\phi$ is not CM, so by Theorem~\ref{thm:isog} it has no rational $\fl$-isogeny, and $G_\fl$ is irreducible. Hence $G_\fl\not\subseteq C_{\rm s}$, and $\chi_{\rm s}\colon G_F\to N_{\rm s}/C_{\rm s}$ is nontrivial. Elements of $N_{\rm s}$ have order dividing $2(Q-1)$, which is prime to $p$.

\emph{Step 1.} An element of projective order $Q+1$ does not lie in $N_{\rm s}$, so by Lemma~\ref{lem:inertl} the reduction at $\fl$ is ordinary. Then $\rhob(I_{F_\fl})$ is cyclic, generated by an element with eigenvalues $(\omega,1)$, $\ord\omega=Q-1>2$. Its trace is nonzero, so it lies in $C_{\rm s}$, and $\chi_{\rm s}$ is unramified at $\fl$.

\emph{Step 2.} So $\chi_{\rm s}$ is unramified at every finite prime and tame at $\infty$. The proof of Proposition~\ref{prop:cft} shows that it is the quadratic constant-field character. Hence $\rhob(I_\infty)\subseteq C_{\rm s}$, $\rhob(\varphi_0)\notin C_{\rm s}$, and $\rhob(\mathrm{Frob}_\fp)\notin C_{\rm s}$ for every $\fp$ of odd degree.

\emph{Step 3: $\deg g\ge1$.} Then $\deg j=(q+1)\deg g>q$, so $\phi$ is split at $\infty$ (Lemma~\ref{lem:split2}), and for a generator $t$ of tame inertia, $\rhob(t)$ has eigenvalues $\zeta^{n-1}\ne\zeta^{-n}$, where $n=\deg g$ and $\zeta$ generates $\F_q^\times$ (Proposition~\ref{prop:split}; $q-1$ is even and $2n-1$ is odd). Since $\rhob(t)\in C_{\rm s}$ is diagonal with entries in $\F_q$, $\rhob(t)^q=\rhob(t)$. Wild inertia has trivial image, so the tame relation gives that $\rhob(\varphi_0)$ commutes with $\rhob(t)$. Hence $\rhob(\varphi_0)$ preserves its two eigenlines and lies in $C_{\rm s}$, contradicting Step~2.

\emph{Step 4: $g\in\F_q^\times$.} For $a\in\F_q$, $\rhob(\mathrm{Frob}_{T-a})\in N_{\rm s}\setminus C_{\rm s}$ has trace $0$. So $\fl$ divides $a_{T-a}$, which lies in $\F_q$ by Theorem~\ref{thm:frob}; thus $a_{T-a}=0$, and $\phi$ is supersingular at $T-a$ by Lemma~\ref{lem:ss}. But its reduction $g\tau+\Delta\tau^2$ is ordinary.
\end{proof}

\begin{proof}[Proof of Theorem~\ref{thm:A}]
The first assertion is Lemma~\ref{lem:notcm}. Let $j\ne0$ and $\deg\fl\ge3$, so $Q\ge27$. Consider the image $\bar G$ of $G_\fl$ in $\mathrm{PGL}_2(\F_\fl)$ and run through Theorem~\ref{thm:dickson}. A cyclic or dihedral subgroup of order prime to $p$ lies in the image of a Cartan subgroup or its normalizer, and one containing an element of order $p$ lies in the image of a Borel subgroup.
\begin{itemize}[leftmargin=*]
\item Borel, which includes $C_{\rm s}$: excluded by Theorem~\ref{thm:isog}, as $\phi$ is not CM.
\item $N_{\rm s}$: excluded by Proposition~\ref{prop:split-good}.
\item $N$, which includes the non-split Cartan: excluded by Corollary~\ref{thm:goodrank2}.
\item $A_4$, $S_4$, $A_5$: their element orders are $\le5$, while Lemma~\ref{lem:inertl} gives an element of projective order $Q\pm1\ge26$.
\item Subfield groups with $Q'\le\sqrt Q$: their element orders are $p$ or divide $Q'\pm1$, and $Q'+1<Q-1$.
\end{itemize}
So $\bar G\supseteq\mathrm{PSL}_2(\F_\fl)$. Then $H=[G_\fl,G_\fl]\subseteq\mathrm{SL}_2(\F_\fl)$ maps onto $\mathrm{PSL}_2(\F_\fl)$, which is perfect, so $H\{\pm1\}=\mathrm{SL}_2(\F_\fl)$. As $\mathrm{SL}_2(\F_\fl)$ is perfect, $\mathrm{SL}_2(\F_\fl)=[H\{\pm1\},H\{\pm1\}]\subseteq H$.

Finally, by Theorem~\ref{thm:det}, $\det\rhob$ is the representation attached to $\psi=T-\Delta\tau$. Choosing $u$ with $u^{q-1}=-\Delta$, $\psi=u^{-1}Cu$ for the Carlitz module $C$, so $\det\rhob=\chi_C\cdot\kappa^{-1}$, where $\chi_C$ is the mod-$\fl$ Carlitz character and $\kappa(\sigma)=\sigma(u)/u$. The character $\kappa$ factors through a constant-field extension, so it is unramified at $\fl$, while $\chi_C$ maps inertia at $\fl$ onto $\F_\fl^\times$ [Ros02, Ch.~12]. So $\det\rhob$ is surjective, and $G_\fl=\mathrm{GL}_2(\F_\fl)$.
\end{proof}

\begin{lemma}[Scalar twists]\label{lem:twist}
For $w\in F^\times$ choose $u$ with $u^{q-1}=w$, and put $\phi^w=u^{-1}\phi u=T+gw\tau+\Delta w^{q+1}\tau^2$. Then $\bar\rho_{\phi,\fl}=\bar\rho_{\phi^w,\fl}\otimes\kappa_w$ with $\kappa_w(\sigma)=\sigma(u)/u\in\F_q^\times$. If $j(\phi)=ch^{q+1}$ with $c\in\F_q^\times$ and $0\ne h\in A$, then $\phi=\phi'^{\,w}$ for $\phi'=T+h\tau+c^{-1}\tau^2$, which has good reduction at every finite prime, and $w=g/h$.
\end{lemma}
\begin{proof}
For $x\in\phi^w[\fl]$, $\sigma(ux)=\kappa_w(\sigma)u\sigma(x)$. For the second claim, $\phi'^{\,w}$ with $w=g/h$ has $\tau$-coefficient $g$ and $\tau^2$-coefficient $c^{-1}(g/h)^{q+1}=g^{q+1}/j=\Delta$.
\end{proof}

\begin{proof}[Proof of Corollary~\ref{cor:A}]
By Lemma~\ref{lem:twist}, $\rhob$ and $\bar\rho_{\phi',\fl}$ have the same image in $\mathrm{PGL}_2(\F_\fl)$, which is $\mathrm{PGL}_2(\F_\fl)$ by Theorem~\ref{thm:A}, as $j(\phi')=j(\phi)\ne0$. The commutator argument in the proof of Theorem~\ref{thm:A} gives $\rhob(G_F)\supseteq\mathrm{SL}_2(\F_\fl)$.
\end{proof}

\begin{remark}
The rank-$2$ Drinfeld modules $\phi$ with $j\in\F_q^\times A^{q+1}\setminus\{0\}$ are exactly those with
$j\ne0$ that are potentially good at every finite prime and satisfy $(q+1)\mid v_\fp(\Delta)$ for
all $\fp$. For other rank-$2$ modules, bad primes impose genuine constraints, which will be
treated elsewhere.
\end{remark}


\end{document}